\documentclass[12pt. oneside]{amsart} 
\usepackage[lmargin=1in,rmargin=1in,
bmargin=1in, tmargin=1in]{geometry}
\usepackage[dvipsnames]{xcolor}
\usepackage{amsmath, amssymb,tikz}
\usepackage{tikz-cd}
\usepackage{tikz}
\usepackage{todonotes}
\usepackage{mathrsfs}
\usepackage{extarrows}
\usepackage{graphicx}
\usepackage[breaklinks, pagebackref]{hyperref}
\usepackage{IEEEtrantools}
\usepackage{mathrsfs}
\usepackage[utf8]{inputenc}
\usepackage[english]{babel}
\usepackage{comment}
\usepackage{csquotes}
\usepackage[shortlabels]{enumitem}
\usepackage{stmaryrd}
\usepackage{manfnt}
\usepackage{colonequals}
\usepackage{dynkin-diagrams} 

\DeclareSymbolFont{bbold}{U}{bbold}{m}{n}
\DeclareSymbolFontAlphabet{\mathbbold}{bbold}

\newcommand{\ZZ}{\mathbb{Z}}
\newcommand{\RR}{\mathbb{R}}

\hypersetup{
    colorlinks=true,
    linkcolor=blue,
    filecolor=magenta, 
    citecolor=red,     
    urlcolor=cyan,
    }

\usepackage{tikz}

\makeatletter
\newcommand*{\encircled}[1]{\relax\ifmmode\mathpalette\@encircled@math{#1}\else\@encircled{#1}\fi}
\newcommand*{\@encircled@math}[2]{\@encircled{$\m@th#1#2$}}
\newcommand*{\@encircled}[1]{%
  \tikz[baseline,anchor=base]{\node[draw,circle,outer sep=0pt,inner sep=.2ex] {#1};}}
\makeatother

\usepackage{pict2e,picture}

\makeatletter
\newcommand{\pnrelbar}{%
  \linethickness{\dimen2}%
  \sbox\z@{$\m@th\prec$}%
  \dimen@=1.1\ht\z@
  \begin{picture}(\dimen@,.4ex)
  \roundcap
  \put(0,.2ex){\line(1,0){\dimen@}}
  \put(\dimexpr 0.5\dimen@-.2ex\relax,0){\line(1,1){.4ex}}
  \end{picture}%
}

\newcommand{\precneq}{\mathrel{\vcenter{\hbox{\text{\prec@neq}}}}}
\newcommand{\prec@neq}{%
  \dimen2=\f@size\dimexpr.04pt\relax
  \oalign{%
    \noalign{\kern\dimexpr.2ex-.5\dimen2\relax}
    $\m@th\prec$\cr
    \noalign{\kern-.5\dimen2}
    \hidewidth\pnrelbar\hidewidth\cr
  }%
}
\makeatother

\usepackage{setspace}\setdisplayskipstretch{}

\usetikzlibrary{decorations.pathreplacing, calligraphy}

\def\smath#1{\text{\scalebox{0.9}{$#1$}}}

\def\sfrac#1#2{\smath{\frac{#1}{#2}}}

\numberwithin{equation}{section}

\newtheorem{theorem}[equation]{Theorem}

\newtheorem{lemma}[equation]{Lemma}

\newtheorem*{corollary*}{Corollary}

\theoremstyle{definition}

\newtheorem{definition}[equation]{Definition}
\newtheorem*{notation*}{Notation}

\newtheorem*{convention*}{Convention}

\theoremstyle{remark}

\newtheorem{example}[equation]{Example}

\usepackage{tikz-cd}
\usepackage{mathrsfs}

\DeclareFontFamily{U}{wncy}{}
\DeclareFontShape{U}{wncy}{m}{n}{<->wncyr10}{}
\DeclareSymbolFont{mcy}{U}{wncy}{m}{n}
\DeclareMathSymbol{\sha}{\mathord}{mcy}{"58}

\usepackage{nicematrix}
\NiceMatrixOptions{cell-space-limits=2pt}

\DeclareFontEncoding{LS1}{}{}
\DeclareFontSubstitution{LS1}{stix}{m}{n}

\makeatletter
  \newcommand*\textmathversion{\csname textmv@\math@version\endcsname}
  \newcommand*\textmv@normal{m}
  \newcommand*\textmv@bold{b}
\makeatother

\usepackage[most]{tcolorbox}

\newtcolorbox{idea}{
  colback=gray!10,
  colframe=gray!60,
  boxrule=0.5pt,
  arc=2mm,
  left=6pt,
  right=6pt,
  top=6pt,
  bottom=6pt
}

\newcommand{\Addresses}{{% additional braces for segregating \footnotesize
  \bigskip
  \footnotesize  
  (Nazir) \textsc{Department of Mathematics, Lahore University of Management Sciences, Lahore, Pakistan}\par\nopagebreak
  \textit{E-mail address}: \texttt{shaheen.nazir@lums.edu.pk}

  \bigskip    

  (Shah)
  \textsc{Department of Mathematics, Bilkent University, Ankara 06800, Türkiye}\par\nopagebreak
  \textit{E-mail address}: \texttt{swshah@bilkent.edu.tr}}}

\begin{document}

\title[Rank growth  in differential posets]{Rank growth in differential posets}     

\author{Shaheen Nazir and Syed Waqar Ali Shah} 
\begin{abstract} 
Let $ P$ be an $ r $-differential poset and $ \Delta^{k} p_{n} $ denote its  $ k $-th  rank difference at rank $ n $.   Using a factorization for the  generating series for the ranks of $ P$,  we prove that $$ \Delta ^{k} p_{n}  \geq  \frac{r^{d}}{2^{d} d!}  \binom{n - d - 1 }{d- 1}  $$
for integers $ 0 \leq k \leq r, d \geq 1 $, $ n \geq 2d  $.    
\end{abstract}

\subjclass[2020]{Primary 16G30; Secondary 16S32, 16W50, 13F05,
15A21, 06A11}

\keywords{}
\maketitle
\section{Introduction} 
Let $ r $ be a positive integer and  $ P $ be an $ r $-differential poset \cite[Definition 1.1]{Stanley}.    Write $ p_{n} = |P_{n}|$ for the size of its $ n $-th rank, with the convention that $ p_{n} = 0 $ for $ n   < 0$.  Recursively define the higher rank differences $ \Delta^{k} p_{n} $  for non-negative $k  $   by setting $ \Delta^{0} p_{n} = p_{n} $ and  $$ \Delta ^{k}   p_{n}  =  \Delta ^{k-1} p_{n}  -   \Delta^{k-1}p_{n-1} $$
for $ k \geq 1  $. 
The goal of this note is to  prove  the  following   lower     bound.    
\begin{theorem}   \label{mainteo}    For  all integers $0\leq k\leq r$, $d\geq1$ and
$n\geq2d$, $$ \Delta ^{k} p_{n}  \geq  \frac{r^{d}}{2^{d} d!}  \binom{n - d - 1 }{d- 1} $$  
\end{theorem}   
This result arose as a byproduct of our ongoing work~\cite{Diffsys}  on  a class of graded 
representations of integral forms of the first Weyl algebra over rings of integers of number fields that we refer to as \emph{differential systems}.  We were led to study these systems (and subobjects of such systems) in an attempt
to salvage two conjectures of Miller and Reiner
\cite[Conjectures~1.1 and~2.4]{Miller-Reiner} for which we had
found counterexamples with the aid of large language models.  
Since the main idea underlying the proof of Theorem~\ref{mainteo}
emerged in this setting, we devote \S\ref{Sec:Diffsys} to a self-contained
exposition of the relevant results from~\cite{Diffsys} and
deduce the stated bound in \S\ref{Sec:proof}.

Let us  record the following immediate consequences.   \smallskip  

\noindent{\emph{Positivity of higher rank differences}}. Taking   $ d =  1  $ in Theorem \ref{mainteo} gives   $$ \Delta ^{k} p_{n}  \geq  \left   \lceil \frac{r}{2}  \right  \rceil \, \,  \text{ for } \,\,  n \geq 2, \,  0 \leq k  \leq r .  $$     In particular, the case  $ k = r $  answers  affirmatively  a question of Stanley and Zanello \cite[Question 15(i)]{StanleyZanello} and the case  $ k = 2 $ gives  \cite[Conjecture~2.3]{Miller-Reiner} for $r\geq2$.

\smallskip

\smallskip 

\noindent{\emph{Growth of rank differences}.}  Since $ d $ is arbitrary  in  Theorem \ref{mainteo},  we see that $$ \lim_{n \to  \infty  }   \frac{\Delta^{k}  p_{n}   }{ n^{s}  } = \infty    $$ 
for $ 0 \leq k \leq r $ and $ s \in \mathbb{R}_{\geq 0 } $.   In particular, $ \Delta p_{n}  \to  \infty $ as $ n \to \infty $  as   conjectured  by  Gaetz and Venkataramana
\cite[Conjecture~3.5]{GaetzVenkat}.    
\smallskip

\subsection{AI Disclosure} While working on their forthcoming paper~\cite{Diffsys}, the authors
used commercially available large language models as exploratory
tools in their investigation of the Miller--Reiner conjectures
for differential posets. The  elementary  observation that   Theorem    \ref{factorizaiton} gives  positivity bounds for higher rank differences  was made by an AI agent in one of our prompts  that had access to several aspects of our theory of differential systems, which we developed over the course of  several months.   The subsequent  lower bound was  obtained  by the  authors while examining the positivity  argument.    
\section{Differential systems}         \label{Sec:Diffsys}

For an integral domain $ R $ and non-zero element $ r \in R $, we define the Weyl-algebra form  $$ A_{1, r}(R) \colonequals  R \langle   \upsilon   , \partial \rangle /  \langle  \partial \upsilon  -  \upsilon  \partial - r   \rangle  . $$
Then $ A_{1, r}(R) $ is a graded associated algebra,   which we equip  with    the  Euler  grading, i.e.,  $ \deg(\upsilon) = 1 $ and $ \deg (\partial) = -1 $. It is easy to see that the commutation relations  
\begin{align}   \label{Wk1}    [\partial  , \upsilon^{k}  ]   &  =    k r   \upsilon ^{k-1} \\
   \label{Wk2}   [\partial^{k}   ,   \upsilon ]   &  =   kr   \partial^{k-1}  
\end{align} 
hold for all    $ k \geq 1 $.  In \cite{Diffsys}, we study the  following  class  of   representations.

\begin{definition}  An  \emph{$ r $-differential system over $ R $} is a $\ZZ$-graded, bounded below,  left $ A_{1, r}(R) $-module  $ M_{\bullet} =  \bigoplus_{n \in \ZZ } M_{n}  $    such that each $ M_{n}$ is a finitely generated free
$R$-module and the grading is compatible with the
Euler grading on $A_{1,r}(R)$, i.e., $$  \upsilon  M_n\subseteq M_{n+1}  \qquad \text{ and } \qquad  \partial M_n\subseteq M_{n-1} . $$ An \emph{adjoint pairing} $ \langle - , - \rangle $ on $ M_{\bullet} $ is a family of symmetric bilinear forms $$ \langle - , -  \rangle_{n} : M_{n} \times M_{n} \to  R   $$
for all $ n $ 
such that $   \langle \upsilon x ,  y \rangle_{n+1}  =   \langle  x  ,   \partial  y  \rangle_{n} $ for all $ x \in M_{n} $ and $ y \in M_{n+1} $.    
\end{definition}

\begin{example}  The representation $ M_{\bullet} =  R[x] $ with $ M_{n} = Rx^{n} $ on which $   \upsilon    $ acts as multiplication by $ x $ and $ \partial $ acts as $ r\frac{d}{dx} $ is an $ r $-differential system.  We refer to it as the \emph{Fock string representation}.    
\end{example}  

\begin{example}  Let $ P $ be an $ r  $-differential poset and $ r \cdot 1_{R} \neq 0 $.   Then $ M_{\bullet} $ given by $ M_{n} := R P_{n} $ with the action of up and down operators forms  an    $ r $-differential  system.  
\end{example}

Fix an $ r $-differential  system $ M_{\bullet} $.  By shifting the grading, we may (and do) assume without loss of  generality that $ M_{n} = 0 $ for $ n < 0 $ for the rest of this note. For each $ n $, let $$ \partial_{n} :  M_{n} \to M_{n-1} , \qquad  \upsilon_{n} :  M_{n}  \to  M_{n+1} $$
denote the restrictions of $ \partial $, $ \upsilon $ to $ M_{n} $,  respectively.  We denote $ \partial\upsilon_{n} = \partial_{n+1}\upsilon_{n} $ and $ \upsilon  \partial_{n} =   \upsilon_{n-1}  \partial_{n}    $.

\begin{lemma}   \label{dufullrank}   If $ R $ has characteristic zero,  $ \partial\upsilon_{n} $ is a full rank operator on $ M_{n} $.   
\end{lemma}   

\begin{proof}    Suppose $ \partial  \upsilon  \cdot  m = 0  $ for non-zero $ m \in M_{n} $.  Let $ j $ be the largest index such that $ \partial ^{j}  m    \neq 0 $.  Then   \eqref{Wk2}  implies that   
\begin{align*} 0=\partial^j(\partial \upsilon m) 
   &    =  \upsilon \partial^{j+1}m+(j+1)r\partial^j m  =    (j+1)r\partial^j m   , 
    \end{align*}   
    contradiction.   
\end{proof} 
%By shifting the grading, we may (and do) assume without loss of  generality that $ M_{n} = 0 $ for $ n < 0 $ for the rest of this note.  
The following is a straightforward  generalization of \cite[Proposition 4.6]{Stanley}.   
\begin{theorem}   Suppose $ R  $ is a field of characteristic zero. Then for each $ n \geq 0 $,  $M_{n}$ admits a decomposition  
\begin{align}   \label{Stanleydecom} M_{n}  & = \bigoplus_{ j = 0}^{n}   \upsilon    ^{j} (\ker \partial_{n-j}) 
\end{align} 
and the endomorphism  $ \partial \upsilon_{n}  \in   \mathrm{End}_{R}(M_{n}) $ acts  as  multiplication by $ (j+1)r $  on the $j$-th summand.     Moreover,  this decomposition is orthogonal   with  respect to  any  adjoint  pairing on $ M_{\bullet} $.    
\end{theorem} 
\begin{proof}   By  Lemma \ref{dufullrank}, the map  $ \partial_{n} :  \upsilon  M_{n-1} \to  M_{n-1} $ is an isomorphism, which implies that $$  M_{n} =  \ker \partial_{n}  \oplus  \upsilon  M_{n-1} . $$
Continuing in this manner for $M _{n-1}$ and so on   gives the desired decomposition.    The  second  claim  follows  from  the relation  \eqref{Wk1}. Finally, since $ \partial\upsilon_n $ is self-adjoint with respect to any adjoint pairing, its eigenspaces corresponding to distinct eigenvalues are pairwise orthogonal.  
\end{proof}    
The next definition abstracts the relation satisfied by the sums of the basis elements in each rank of a differential poset and is inspired by \cite[Theorem 2.3]{Stanley}.  
\begin{definition} A \emph{marking} of an $ r $-differential system $ M_{\bullet} =   \bigoplus_{n  \geq   0   }     M_{n} $ is a sequence $ m_{n} \in M_{n }  $
such that $  \partial m_{n+1}  =  \upsilon  m_{n-1} + r m_{n} $ for all $ n  \geq 0 $, where $ m_{-1} =  0   $.   Equivalently,   the formal series $ m(z) = \sum_{n \geq 0 }  m_{n} z^{n} \in M_{\bullet}  \llbracket z \rrbracket $ satisfies
\begin{equation}   \label{markingrelation}   \partial  m(z)  =  (rz + z^{2}  \upsilon   ) m(z)   
\end{equation}    
where $ \partial $  and  $ \upsilon $ act on $ m(z) $ componentwise.    
\end{definition} 
We are primarily interested in the case when $ R $ is a field of characteristic zero, which we assume for the rest of this section.  Observe that for the Fock-string representation $ R[x]$, a marking $ m(z) $ is a formal  series    $ m(z) = \sum_{n \geq 0 } \lambda_{n} x^{n} z^{n}$ for some $ \lambda_{n} \in R  $ and  \eqref{markingrelation}  specializes  to    $   r  \frac { \partial m(z)} { \partial x }   =  (rz + z^{2} x)  m(z)     $. The general solution of  the  prescribed  form   for this differential equation  is   $$ m(z) = \lambda_{0} \,   \mathrm{exp} (zx +  \tfrac{z^{2} x^{2}}{2r} ) $$ where $  \lambda_{0}  \in  R $ is  arbitrary.   One can  generalize this example to arbitrary  as follows. 
Let   $ \pi_{n} :  M_{n} \to  \ker \partial_{n}    $    denote projection onto the zeroth summand in the decomposition  \eqref{Stanleydecom} and fix a marking $ (m_n)_{n\geq0} $ of $ M_\bullet  $.
\begin{lemma}   \label{explemma}  As   formal power series in $ z $,   $$  m(z) =  \mathrm{exp}\left(  z  \upsilon +   \frac{ z^{2}  \upsilon    ^{2}}{2r}   \right )    \sum_{n \geq 0 } \pi_{n}(m_{n}) z^{n} . $$     
\end{lemma}
\begin{proof}  Let us  $ f(x)   \colonequals \mathrm{exp} \big ( -zx - \frac{z^{2}x^{2}}{2r} \big ) $ and $  g(z)  \colonequals   f(\upsilon)  m(z) $. Using \eqref{Wk1}, one finds that $$   \left [ \partial  ,  f(\upsilon)  \right ] =  r f'(\upsilon) =   - (rz  + z^{2}  \upsilon) \cdot  f(\upsilon)  .  $$ 
It follows from  (\ref{markingrelation})   that
\begin{align*} \partial g(z) & =   \big  (  \partial   f(\upsilon)   \big   )    m(z)  \\
&  =  \big ( f(\upsilon) \partial   -( rz  + z^{2}  \upsilon )  f(\upsilon)   \big   )   m(z) \\
& = f(\upsilon)  \big (\partial m(z) - (rz + z^{2} \upsilon) m(z)  \big )   \\
&   = 0 .  
\end{align*}
Writing  $  g(z) =  \sum_{n\geq0}g_nz^n $, we have $ g_n\in\ker\partial_n$. By construction, $ g_n-m_n\in\upsilon M_{n-1} = \ker   \pi_{n} $. The decomposition therefore implies that \(g_n=\pi_n(m_n)\) for every \(n\geq0\).
\end{proof}

\begin{theorem}   \label{factorizaiton}     Let $ \langle - ,   -    \rangle $ be an adjoint pairing on $ M_{\bullet} $. Then as formal power series in $ z $,  $$ \sum_{ n \geq 0  }    \langle  m_{n}, m_{n} \rangle_{n}   z^{n}       =  \frac{ e^{rz/(1-z)}}{(1-z^2)^{\frac{1}{2}}}   \sum_{  n  \geq  0  }  \langle  \pi_{n}(m_{n}), \pi_{n}(m_{n}) \rangle_{n} z^{n}  .   $$ 
\end{theorem} 

\begin{proof}   Set $ \gamma_{n} = \pi_{n}(m_{n}) $ and define $ a_{j} \in R $  via $   \mathrm{exp} \big ( x  +  \sfrac{x^{2}}{2r}   \big    )  = \sum_{j \geq 0 } a_{j} x^{j}   $.  By Lemma \ref{explemma}, 
\begin{align*}   \sum_{n \geq 0}  m_{n} z^{n}   &   =   \bigg(  \sum_{ j \geq 0 }  a _{j} \upsilon^{j} z^{j}  \bigg  )    \bigg ( \sum_{n \geq 0 } \gamma _{n} z^{n}   \bigg )  =  \sum_{ n \geq 0 }  \sum_{ j  =  0  }^{n}   a_{j}  \upsilon^{j} (\gamma_{n-j})  z^{n}   .     
\end{align*} 
Thus $ m_{n}  =   \sum_{ j  =  0 } ^{n} a_{j}   \upsilon^{j} (\gamma_{n-j})  $.  Now  repeated application of \ref{Wk1} implies that $$ \partial^{j} \upsilon^{j} \gamma  = r^{j} j! \gamma $$ 
for $ \gamma \in  \ker \partial $.  Applying tha pairing $ \langle -, - \rangle $ and using  \eqref{Stanleydecom} gives  $$   \langle   m_{n}  ,  m_{n}  \rangle  =   \sum_{ j = 0 }^{n}   r^{j} \,  j!  \,    a_{j}^{2}  \,  \langle   \gamma _{n-j} ,   \gamma _{n-j}  \rangle_{n-j}  $$
which readily implies that $$ \sum_{n \geq 0 }  \langle m_{n} , m_{n} \rangle  _ {  n  }   z^{n} = \bigg (    \sum_{ j \geq 0 }  r^{j} j! a_{j}^{2} z^{j}  \bigg )  \bigg ( \sum_{n \geq  0   }    \langle \gamma_{n} ,  \gamma_{n}  \rangle  _ { n }    z^{n}    \bigg )  .    $$
It is then elementary to check that the series in the  first factor is $ e^{rz/(1-z)}(1-z^{2})^{-\frac{1}{2}} $.    
\end{proof} 
 
\section{Proofs of main result}   
\label{Sec:proof}    

Assume now that $ P $ is a differential poset and $ M_{\bullet} = \bigoplus M_{n} $ is the differential system over $ \mathbb{R}  $  obtained by setting $ M_{n} = \bigoplus_{x \in P_{n}}  \RR x $. The canonical inner products on the $ M_n $  for which the distinguished bases are orthonormal  define an adjoint pairing on \(M_\bullet\).   Moreover, $$ m_{n} = \sum_{ x \in P_{n}} x   $$  is a marking of $ M_{\bullet} $ \cite[Theorem 2.3]{Stanley}. Denote $  \gamma _{n} =  \pi_{n}(m_{n}) $. 

\begin{proof}[Proof of Theorem \ref{mainteo}]     Clearly, $ p_{n} = \langle m_{n}, m_{n} \rangle  _  {  n   } $.    By   Theorem   \ref{factorizaiton},  $$ \sum_{n \geq  0}  \Delta^{k}  p_{n} z^{n}   =   \frac{(1-z)^{k}  e^{rz/(1-z)}}{(1-z^{2})^{\frac{1}{2}}} \sum_{ n \geq  0 }    \langle   \gamma   _{n} ,   \gamma_{n}  \rangle    _   {   n    }     z^{n}  $$
for all $ k \geq  0   $.  Now  note that   
\begin{align*} (1-z)^{k} e^{rz/(1-z)} &  =    \mathrm{exp}  \bigg ( k  \,  \mathrm{log}(1-z)  +  \frac{rz}{1-z}   \bigg  ) =   \mathrm{exp}  \bigg ( \sum_{ m \geq 1 }  (r - k/m)   z^{m}    \bigg ) 
\end{align*} 
Assume henceforth that $ k\leq r$ . Observe that the series $ \sum_{n\geq0} \langle\gamma_{n} ,  \gamma_{n}\rangle_{n} z^n $  has nonnegative coefficients and constant term one.    Set $ f(z) = \sum_{m \geq 1 } (r-k/m) z^{m} $. Since $ f(z) $ has non-negative coefficients, so does $ \mathrm{exp}(f(z)) $.  Since $ (1-z^{2})^{-\frac{1}{2}} $ has non-negative coefficients and constant term one, we see that  
\begin{align*}  \Delta^{k} p_{n}  \geq [z^{n}]  e^{f(z)}   \geq   \frac{1}{d!} [z^{n}] f(z)^{d}   
\end{align*} 
for each $ d \geq 1 $, where $[z^{n}] h(z)$ denotes the $n$-th coefficient of a series $ h(z) $.    
Since $ r - k/m \geq r/2 $ for $ m \geq 2 $, we see that $ f(z) $ majorizes  the series $$  g(z) :=   \frac{r}{2} \sum_{m\geq2}z^{m} =   \frac{rz^{2}}{2(1-z)}   .  $$ 
and so $ f(z)^{d} $ dominates $ g(z)^{d} $. 
It follow that \[ \Delta^{k} p_{n}   \geq  \frac{1}{d!} [z^{n}]  g(z)^{d}   = \frac{r^{d}}{2^{d} d!}   [z^{n-2d}](1-z)^{-d}    =    \frac{r^{d}}{2^{d} d!}  \binom{n-d-1}{d-1}.  \qedhere   \]
\end{proof}    
\bibliographystyle{amsalpha}
\bibliography{refs}{}

\providecommand{\bysame}{\leavevmode\hbox to3em{\hrulefill}\thinspace}
\providecommand{\MR}{\relax\ifhmode\unskip\space\fi MR }
\providecommand{\MRhref}[2]{%
  \href{http://www.ams.org/mathscinet-getitem?mr=#1}{#2}
}
\providecommand{\href}[2]{#2}
\begin{thebibliography}{MR09}

\bibitem[GV20]{GaetzVenkat}
Christian Gaetz and Praveen Venkataramana, \emph{Path counting and rank gaps in differential posets}, Order \textbf{37} (2020), no.~2, 279--286. \MR{4123382}

\bibitem[MR09]{Miller-Reiner}
Alexander Miller and Victor Reiner, \emph{Differential posets and {S}mith normal forms}, Order \textbf{26} (2009), no.~3, 197--228. \MR{2544610}

\bibitem[NS]{Diffsys}
Shaheen Nazir and Syed Waqar~Ali Shah, \emph{Differential systems and the {Miller--Reiner} conjectures}, In preparation.

\bibitem[Sta88]{Stanley}
Richard~P. Stanley, \emph{Differential posets}, J. Amer. Math. Soc. \textbf{1} (1988), no.~4, 919--961. \MR{941434}

\bibitem[SZ12]{StanleyZanello}
Richard~P. Stanley and Fabrizio Zanello, \emph{On the rank function of a differential poset}, Electron. J. Combin. \textbf{19} (2012), no.~2, Paper 13, 17. \MR{2928628}

\end{thebibliography}

\Addresses
\end{document}